\documentclass[11pt]{amsart}

\usepackage{amsmath,amssymb,amsthm,mathtools}
\usepackage[margin=1.15in]{geometry}
\usepackage{enumitem}
\usepackage{tikz}
\usepackage[colorlinks=true,linkcolor=blue!50!black,citecolor=green!40!black,urlcolor=blue!50!black]{hyperref}

\newtheorem{theorem}{Theorem}[section]
\newtheorem{proposition}[theorem]{Proposition}
\newtheorem{lemma}[theorem]{Lemma}
\newtheorem{corollary}[theorem]{Corollary}

\newtheorem*{theoremA}{Theorem A}
\newtheorem*{corollaryB}{Corollary B}
\newtheorem*{corollaryA1}{Corollary A$'$}
\newtheorem*{corollaryA2}{Corollary A$''$}
\theoremstyle{definition}
\newtheorem{definition}[theorem]{Definition}
\newtheorem{example}[theorem]{Example}
\newtheorem{notation}[theorem]{Notation}
\theoremstyle{remark}
\newtheorem{remark}[theorem]{Remark}

\newcommand{\C}{\mathbb{C}}
\newcommand{\Z}{\mathbb{Z}}
\newcommand{\Q}{\mathbb{Q}}
\newcommand{\ZZ}{\mathbb{Z}/2}
\newcommand{\Sk}{\mathcal{S}}
\newcommand{\SL}{\mathrm{SL}_2(\C)}
\newcommand{\PSL}{\mathrm{PSL}_2(\C)}
\newcommand{\Hom}{\operatorname{Hom}}
\newcommand{\tr}{\operatorname{tr}}
\newcommand{\lk}{\operatorname{lk}}
\newcommand{\PD}{\operatorname{PD}}
\newcommand{\Spec}{\operatorname{Spec}}
\newcommand{\coker}{\operatorname{coker}}
\newcommand{\im}{\operatorname{im}}
\newcommand{\Stab}{\operatorname{Stab}}
\newcommand{\pit}{\widetilde{\pi}}
\newcommand{\Abar}{\overline{A}}
\newcommand{\eps}{\varepsilon}

\title[Skein modules at fourth roots of unity]{Kauffman bracket skein modules at fourth roots of unity\\ and $\mathrm{PSL}_2(\mathbb{C})$-character varieties}

\author{Renaud Detcherry}
\address{Institut de Math\'ematiques de Bourgogne, UMR 5584 CNRS, Universit\'e Bourgogne Franche-Comt\'e, F-21000 Dijon, France}
\email{renaud.detcherry@u-bourgogne.fr}

\date{December 8, 2026}

\begin{document}

\begin{abstract}
Let $M$ be a closed oriented $3$-manifold and let $\Sk_{\pm i}(M)$ be its Kauffman bracket skein module over $\C$ with the parameter $A$ specialised to a primitive fourth root of unity. This module is graded by $H_1(M;\ZZ)$. We show that each graded piece $\Sk^h_{\pm i}(M)$ is isomorphic to an isotypic component of a ``twisted'' $\SL$-character ring of $\pi_1(M)$, namely the ring of characters of the central extension of $\pi_1(M)$ classified by $w=\PD(h+x_0)\in H^2(M;\ZZ)$ that send the central element to $-I$. Here $x_0\in H_1(M;\ZZ)$ is a canonical class determined by the cube map $a\mapsto a^3$ on $H^1(M;\ZZ)$; it vanishes when $H_1(M;\Z)$ has no $2$-torsion. Taking invariants, every connected component of the $\PSL$-character variety of $M$ (lifting or not) appears. For $h=0$ and $H_1(M;\Z)$ without $2$-torsion this recovers a theorem of Frohman, Kania-Bartoszynska and L\^e. As an application, combined with a criterion of Belletti--Detcherry and a theorem of Zentner, we prove that the skein module $\Sk(M)$ over $\Z[A^{\pm1}]$ of every closed oriented $3$-manifold that is not irreducible has $(A^2+1)$-torsion. This settles a question of Przytycki (Problem~1.92(F) in Kirby's list).
\end{abstract}

\maketitle

\setcounter{tocdepth}{1}

\section{Introduction}

\subsection{Skein modules and character varieties}

Let $M$ be a compact oriented $3$-manifold. The \emph{Kauffman bracket skein module} $\Sk(M)$, introduced by Przytycki~\cite{Prz91} and Turaev~\cite{Tur88}, is the $\Z[A^{\pm1}]$-module spanned by isotopy classes of framed links in $M$ (including the empty link), modulo the Kauffman bracket relations recalled in Section~\ref{sec:skein}. For $\zeta\in\C^*$ we write
\[
\Sk_\zeta(M)=\Sk(M)\otimes_{\Z[A^{\pm1}]}\C,\qquad A\mapsto \zeta .
\]

Skein modules at special values of $A$ are closely tied to representation varieties. The prototype is the following theorem of Bullock~\cite{Bul97} and Przytycki--Sikora~\cite{PS00}: at $A=-1$, the skein module $\Sk_{-1}(M)$ is a commutative algebra under disjoint union, and it is naturally isomorphic to the (unreduced) coordinate ring of the $\SL$-character variety of $\pi_1(M)$, a knot $K$ being sent to the function $\rho\mapsto-\tr\rho(K)$.

This note is about the next simplest values, the primitive fourth roots of unity $A=\pm i$. Here two new phenomena appear.
\begin{itemize}
\item At $A=\pm i$ a crossing change multiplies a skein by $-1$ (Lemma~\ref{lem:crossingchange}). So disjoint union is no longer well defined on $\Sk_{\pm i}(M)$, and $\Sk_{\pm i}(M)$ is in general not an algebra.
\item The module $\Sk_\zeta(M)$ is graded by $H_1(M;\ZZ)$ (Lemma~\ref{lem:grading}), and the different graded pieces behave very differently.
\end{itemize}
Sikora~\cite{Sik01} described $\Sk_{\pm i}(M)$ when $M$ is a submanifold of a rational homology sphere without $2$-torsion, or a thickened surface. Marché~\cite{Mar11} described the skein algebra of a surface at $A=\sqrt{-1}$. Frohman, Kania-Bartoszynska and L\^e~\cite{FKL23} showed that the \emph{even part} $\Sk^0_{\pm i}(M)$ carries a natural commutative algebra structure, and identified it with the coordinate ring of the variety of $\PSL$-characters of $\pi_1(M)$ that lift to $\SL$ (under a hypothesis on $2$-torsion, see Remark~\ref{rem:FKL}). The aim of this note is to describe \emph{all} graded pieces.

\subsection{The main theorem}

To state the result we need three ingredients, explained in detail in Sections~\ref{sec:twisted} and~\ref{sec:topology}.

\smallskip\noindent\textbf{(1) Central extensions.} An element $c\in H^2(\pi_1(M);\ZZ)$ classifies a central extension
\[
1\to\{1,z\}\to \pit_c\to\pi_1(M)\to 1 .
\]
The natural map $H^2(\pi_1(M);\ZZ)\to H^2(M;\ZZ)$ is injective, so for $w\in H^2(M;\ZZ)$ lying in its image we write $\pit_w$ for the extension classified by the unique preimage of $w$.

\smallskip\noindent\textbf{(2) Twisted character rings.} For a group $G$ let $S(G)$ be the \emph{skein algebra of $G$} of Przytycki--Sikora: the commutative $\C$-algebra generated by symbols $x_g$, $g\in G$, subject to $x_1=2$ and $x_gx_h=x_{gh}+x_{gh^{-1}}$. Its points are the characters $g\mapsto\tr\rho(g)$ of representations $\rho\colon G\to\SL$. For $w$ in the image of $H^2(\pi_1M;\ZZ)$ set
\[
R_w(M)=S(\pit_w)\big/\bigl(x_{gz}+x_g:\ g\in\pit_w\bigr),
\]
and $R_w(M)=0$ otherwise. The points of $R_w(M)$ are the characters of representations $\rho\colon\pit_w\to\SL$ with $\rho(z)=-I$, i.e.\ of the lifts of $\PSL$-representations of $\pi_1(M)$ with obstruction class $w$. The group $H^1(M;\ZZ)=\Hom(\pi_1M,\ZZ)$ acts on $R_w(M)$ by $x_g\mapsto(-1)^{s(g)}x_g$, and the corresponding eigenspace decomposition is a grading
\[
R_w(M)=\bigoplus_{h\in H_1(M;\ZZ)} R_w(M)_h .
\]
The degree-$0$ part $R_w(M)^{H^1(M;\ZZ)}$ is the (unreduced) coordinate ring of the component $X^w_{\PSL}(M)$ of the $\PSL$-character variety consisting of characters with obstruction class $w$.

\smallskip\noindent\textbf{(3) The cube class.} For a closed oriented $3$-manifold the map $H^1(M;\ZZ)\to\ZZ$, $a\mapsto\langle a^3,[M]\rangle$ is \emph{linear} (Lemma~\ref{lem:cubelinear}). Hence there is a unique class $x_0\in H_1(M;\ZZ)$ with
\[
\langle a,x_0\rangle=\langle a\cup a\cup a,[M]\rangle\qquad\text{for all }a\in H^1(M;\ZZ).
\]
Equivalently, $x_0\cdot F\equiv\chi(F)\pmod 2$ for every closed embedded surface $F\subset M$ (Lemma~\ref{lem:cubechi}). If $H_1(M;\Z)$ has no $2$-torsion then $x_0=0$.

\begin{theoremA}
Let $M$ be a closed oriented $3$-manifold, $\zeta\in\{i,-i\}$, and $h\in H_1(M;\ZZ)$. Put $w=\PD(h+x_0)\in H^2(M;\ZZ)$. Then there is an isomorphism of $\C$-vector spaces
\[
\Sk^h_\zeta(M)\;\cong\;R_w(M)_h .
\]
In particular $\Sk^h_\zeta(M)=0$ if $w$ is not the obstruction class of any $\PSL$-representation of $\pi_1(M)$. The isomorphism sends a framed link $L=K_1\cup\dots\cup K_r$ with $[L]=h$ to $\pm i^{k}\prod_j x_{\widetilde{g}_j}$, where $\widetilde g_j\in\pit_w$ lifts the homotopy class of $K_j$ and the power of $i$ is given by an explicit normalisation (Section~\ref{sec:proof}).
\end{theoremA}

Thus, as $h$ ranges over $H_1(M;\ZZ)$, the class $w=\PD(h+x_0)$ ranges over all of $H^2(M;\ZZ)$, and the graded pieces of $\Sk_{\pm i}(M)$ see every component of the $\PSL$-character variety, each one exactly once. The even part $\Sk^0_{\pm i}(M)$ corresponds to $w=\PD(x_0)$; this is the component of liftable characters exactly when $x_0=0$.

\begin{corollaryA1}[{\cite{FKL23}}]
If $H_1(M;\Z)$ has no $2$-torsion then $\Sk^0_{\pm i}(M)\cong S(\pi_1M)^{H^1(M;\ZZ)}$, the unreduced coordinate ring of the variety of $\PSL$-characters that lift to $\SL$.
\end{corollaryA1}

The isotypic part of a ring could a priori vanish at points with a non-trivial stabiliser. The shift by $x_0$ is exactly what rules this out (Lemma~\ref{lem:stabharmless}), and we obtain:

\begin{corollaryA2}
For every $h\in H_1(M;\ZZ)$, $\dim_\C\Sk^h_{\pm i}(M)\geq|X^{\PD(h+x_0)}_{\PSL}(M)|$. In particular $\dim_\C\Sk_{\pm i}(M)\geq|X_{\PSL}(M)|$, the number of $\PSL$-characters of $\pi_1M$.
\end{corollaryA2}

The simplest manifold with $x_0\neq0$ is $\mathbb{RP}^3$. There the even part lives on the \emph{non-liftable} $\PSL$-character, and the odd part on the trivial one (Example~\ref{ex:RP3}). So the shift by $x_0$ cannot be omitted.

\subsection{Torsion in skein modules of reducible manifolds}

A closed oriented $3$-manifold is \emph{irreducible} if every embedded $2$-sphere bounds a ball. Przytycki conjectured that the skein module of a $3$-manifold containing an essential (non-ball-bounding) sphere has torsion; this is Problem~1.92(F) in Kirby's problem list~\cite{Kir97} (see~\cite{GSZ23,BD24} for recent discussion). Known cases include $S^1\times S^2$ (Hoste--Przytycki~\cite{HP95}), $\mathbb{RP}^3\#\mathbb{RP}^3$ (Mroczkowski~\cite{Mro11}), $\mathbb{RP}^3\#L(p,1)$ with $p$ even (Belletti--Detcherry~\cite{BD24}), and, using instanton gauge theory, all connected sums with at least two prime summands different from $\mathbb{RP}^3$ (Ghosh--Sivek--Zentner~\cite{GSZ23}). Theorem~A gives a uniform proof covering all cases.

\begin{corollaryB}
Let $M$ be a closed oriented $3$-manifold that is not irreducible. Then $\Sk(M)=\Sk(M;\Z[A^{\pm1}])$ has $(A^2+1)$-torsion. In particular this answers Przytycki's question (Kirby's Problem~1.92(F)) affirmatively.
\end{corollaryB}

The proof (Section~\ref{sec:torsion}) has three ingredients:
\begin{enumerate}[label=(\roman*)]
\item a criterion of Belletti and Detcherry~\cite{BD24}: if $\dim_\C\Sk_{i}(M)=\infty$ then $\Sk(M)$ has $(A^2+1)$-torsion;
\item a theorem of Zentner~\cite{Zen18}, which implies that every closed $3$-manifold other than $S^3$ has a non-trivial (equivalently, non-central) $\PSL$-representation;
\item the classical trick of \emph{twisting} a representation of a free product $G_1*G_2$ by conjugating it on one factor only, which produces a positive-dimensional family of characters.
\end{enumerate}
By (ii) and (iii), some component of the $\PSL$-character variety of $M$ is positive-dimensional, and by Corollary~A$''$ the corresponding graded piece of $\Sk_{\pm i}(M)$ is infinite-dimensional; (i) then gives the torsion.

\subsection{How to read this note}

Sections~\ref{sec:skein}--\ref{sec:topology} collect background with proofs or precise references; a reader familiar with skein modules may skim Section~\ref{sec:skein}. Section~\ref{sec:proof} proves Theorem~A in six steps; the overview in Subsection~\ref{subsec:strategy} explains the idea. Section~\ref{sec:examples} works out examples, which we recommend reading alongside the proof. Section~\ref{sec:torsion} proves Corollary~B, and Section~\ref{sec:remarks} lists questions.

\subsection*{AI statement}
Claude Opus 5.5 was used to obtain the mathematical content, and to write the paper.

\subsection*{Acknowledgements} The author thanks G. Belletti, E. Kalfagianni, A. Sikora for their interest and helpful comments. The author was informed that G. Belletti arrived at Theorem A independently using Astra, but decided not to publish their draft. The IMB, host institution of the author, receives support from the EIPHI Graduate School (contract ANR-17-EURE-0002).

\subsection*{Conventions}
All manifolds are compact, connected and oriented. Links are unoriented and framed unless said otherwise; the empty link is allowed. Homology and cohomology with $\ZZ$ coefficients are written $H_*(\,\cdot\,;\ZZ)$; we use Poincaré duality $\PD\colon H_1(M;\ZZ)\xrightarrow{\cong}H^2(M;\ZZ)$ and the evaluation pairing $\langle a,x\rangle$ between $H^1$ and $H_1$, so that $\langle a,x\rangle=\langle a\cup\PD(x),[M]\rangle$. Unless stated otherwise skein modules have coefficients in $\C$.

\section{Skein modules}\label{sec:skein}

\subsection{Definition}

A \emph{framed link} in $M$ is an embedding of a disjoint union of annuli $S^1\times[0,1]$ into $M$, considered up to isotopy; equivalently, a link with a nowhere-tangent normal vector field. When $M=F\times[0,1]$ we draw framed links as diagrams on $F$ with the \emph{blackboard framing}.

\begin{definition}
Let $R$ be a commutative ring and $A\in R^\times$. The \emph{Kauffman bracket skein module} $\Sk(M;R)$ is the quotient of the free $R$-module on isotopy classes of framed links in $M$ by the submodule spanned by
\begin{align}
L_X - A\,L_0 - A^{-1}L_\infty, \label{eq:KB1}\\
L\sqcup U + (A^2+A^{-2})\,L. \label{eq:KB2}
\end{align}
In~\eqref{eq:KB1}, $L_X,L_0,L_\infty$ are framed links that coincide outside a ball $B$, inside which they look like a crossing, its $A$-smoothing and its $B$-smoothing respectively. In~\eqref{eq:KB2}, $U$ is a trivial framed knot contained in a ball disjoint from $L$.
\end{definition}

We use the standard convention in which a positive kink contributes $-A^3$ (see below); with this convention the $A$-smoothing of a positive crossing (for any orientation of the strands) is its oriented, or Seifert, smoothing, and the $A$-smoothing of a negative crossing is the other one. We write $\Sk(M)=\Sk(M;\Z[A^{\pm1}])$ and $\Sk_\zeta(M)=\Sk(M;\C)$ with $A=\zeta$.

Two consequences of the relations are used repeatedly. Adding a positive kink (a curl with writhe $+1$) multiplies a skein by $-A^{3}$, and adding a negative kink multiplies it by $-A^{-3}$. Indeed, smoothing the crossing of a positive curl gives $A\cdot(-A^2-A^{-2})+A^{-1}=-A^3$.

\subsection{The $H_1(M;\ZZ)$-grading}

\begin{lemma}\label{lem:grading}
For every $\zeta$ there is a direct sum decomposition
\[
\Sk_\zeta(M)=\bigoplus_{h\in H_1(M;\ZZ)}\Sk^h_\zeta(M),
\]
where $\Sk^h_\zeta(M)$ is spanned by links whose mod-$2$ homology class is $h$.
\end{lemma}

\begin{proof}
The free module on links is graded by the mod-$2$ class of the link. The three links $L_X,L_0,L_\infty$ in~\eqref{eq:KB1} have the same mod-$2$ class: as mod-$2$ cycles they differ inside a ball, and any two mod-$2$ cycles that agree outside a ball and are cycles there differ by a cycle supported in the ball, which is a boundary. Similarly $L\sqcup U$ and $L$ have the same class. Hence the relations are homogeneous and the quotient inherits the grading.
\end{proof}

\subsection{The case $A=-1$}

\begin{definition}[Przytycki--Sikora~\cite{PS00}]
For a group $G$ let $S(G)$ be the commutative $\C$-algebra generated by symbols $x_g$, $g\in G$, with relations
\[
x_1=2,\qquad x_gx_h=x_{gh}+x_{gh^{-1}}\quad(g,h\in G).
\]
\end{definition}

The relations are the trace identities $\tr(1)=2$ and $\tr(a)\tr(b)=\tr(ab)+\tr(ab^{-1})$ in $\SL$. They imply $x_g=x_{g^{-1}}$ and $x_{hgh^{-1}}=x_g$. For every representation $\rho\colon G\to\SL$ there is an algebra homomorphism $S(G)\to\C$, $x_g\mapsto\tr\rho(g)$, and every algebra homomorphism $S(G)\to\C$ arises this way~\cite{PS00} (this is a form of the classical fact that $\SL$-characters are determined by trace functions). For finitely generated $G$, the algebra $S(G)$ modulo its nilradical is the coordinate ring of the $\SL$-character variety of $G$~\cite{PS00}. We call $S(G)$ the \emph{unreduced} coordinate ring.

\begin{theorem}[Bullock~\cite{Bul97}, Przytycki--Sikora~\cite{PS00}]\label{thm:PS}
The map sending a framed link $L=K_1\cup\dots\cup K_r$ to
\[
P_L:=\prod_{j=1}^r\bigl(-x_{g_j}\bigr)\in S(\pi_1M),
\]
where $g_j$ is the (free) homotopy class of $K_j$, induces an isomorphism $\Sk_{-1}(M)\cong S(\pi_1M)$.
\end{theorem}

The sign $-x_g$ is forced by the value $-2$ of the unknot at $A=-1$. Since $x_g$ only depends on the conjugacy class of $g$ and $x_g=x_{g^{-1}}$, $P_L$ is well defined for unoriented links.

\begin{remark}[Grading and sign action on $S(G)$]\label{rem:SGgrading}
The relations of $S(G)$ are homogeneous for the grading $\deg x_g=[g]\in H_1(G;\ZZ)$, so $S(G)=\bigoplus_{x}S(G)_x$. The group $\Hom(G,\ZZ)$ acts on $S(G)$ by algebra automorphisms $x_g\mapsto(-1)^{s(g)}x_g$ (this corresponds to multiplying a representation by the sign character $(-1)^s$). Since $\Hom(G,\ZZ)$ is the Pontryagin dual of $H_1(G;\ZZ)$, the graded piece $S(G)_x$ is exactly the eigenspace for the character $s\mapsto(-1)^{s(x)}$. Under Theorem~\ref{thm:PS} this grading matches the grading of Lemma~\ref{lem:grading}.
\end{remark}

\subsection{What changes at $A=\pm i$}

\begin{lemma}\label{lem:crossingchange}
Let $\zeta=\pm i$. In $\Sk_\zeta(M)$:
\begin{enumerate}[label=(\alph*)]
\item if $L_X$ and $L_{\overline X}$ differ by a crossing change, then $L_{\overline X}=-L_X$;
\item adding a positive kink multiplies a skein by $\zeta$; adding a negative kink multiplies it by $-\zeta$;
\item the trivial knot has value $2$.
\end{enumerate}
\end{lemma}

\begin{proof}
For a crossing $X$ with smoothings $L_0$ (the $A$-smoothing) and $L_\infty$, the mirror crossing $\overline X$ has $A$-smoothing $L_\infty$. Hence $L_X=\zeta L_0+\zeta^{-1}L_\infty$ and $L_{\overline X}=\zeta L_\infty+\zeta^{-1}L_0$. Since $\zeta^{-1}=-\zeta$, we get $L_{\overline X}=-L_X$. Parts (b) and (c) follow from $-\zeta^3=\zeta$, $-\zeta^{-3}=-\zeta$ and $-\zeta^2-\zeta^{-2}=2$.
\end{proof}

So at $A=\pm i$ a skein is determined, up to a fourth root of unity, by the free homotopy classes of its components. The whole difficulty is to keep track of this root of unity consistently.

\section{$\mathrm{PSL}_2(\mathbb{C})$-representations and twisted character rings}\label{sec:twisted}

\subsection{The obstruction class}

Since $\SL\to\PSL$ is a central extension by $\{\pm I\}$, every representation $\bar\rho\colon\pi\to\PSL$ of a group $\pi$ has an obstruction class $w(\bar\rho)\in H^2(\pi;\ZZ)$: the class of the pulled-back extension $\{(g,A)\in\pi\times\SL:\bar\rho(g)=\pm A\}$. It vanishes if and only if $\bar\rho$ lifts to $\SL$. For a manifold $M$ with $\pi=\pi_1(M)$ we also write $w(\bar\rho)$ for the image in $H^2(M;\ZZ)$.

\begin{lemma}\label{lem:H2injective}
For any connected CW complex $X$ with fundamental group $\pi$, the map $H^2(\pi;\ZZ)\to H^2(X;\ZZ)$ induced by a classifying map $X\to B\pi$ is injective.
\end{lemma}

\begin{proof}
One can build $B\pi$ from $X$ by attaching cells of dimension $\geq 3$. The pair $(B\pi,X)$ is therefore $2$-connected, so $H^2(B\pi,X;\ZZ)=0$, and the long exact sequence of the pair gives injectivity.
\end{proof}

\begin{lemma}[Evaluating extension classes on surfaces]\label{lem:surfaceeval}
Let $1\to\{1,z\}\to E\to\pi\to1$ be a central extension with class $c\in H^2(\pi;\ZZ)$, let $F$ be a closed surface and $\phi\colon\pi_1F\to\pi$ a homomorphism. If $F$ is orientable of genus $g$ with standard generators $a_1,b_1,\dots,a_g,b_g$, then for arbitrary lifts $\tilde a_i,\tilde b_i\in E$ of $\phi(a_i),\phi(b_i)$,
\[
\prod_{i=1}^g[\tilde a_i,\tilde b_i]=z^{\langle\phi^*c,[F]\rangle}.
\]
If $F$ is non-orientable with generators $c_1,\dots,c_k$ and relation $c_1^2\cdots c_k^2=1$, the same holds with $\prod\tilde c_i^{\,2}$.
\end{lemma}

This is the standard description of $H^2(\pi_1F;\ZZ)\cong\ZZ$ via central extensions; the left-hand side does not depend on the lifts because $z$ is central.

\subsection{Twisted character rings}

\begin{definition}\label{def:Rw}
Let $M$ be closed and $w\in H^2(M;\ZZ)$. If $w$ is the image of a (necessarily unique) class $c\in H^2(\pi_1M;\ZZ)$, let $\pit_w=\pit_c$ be the corresponding central extension with central element $z$, and set
\[
R_w(M)=S(\pit_w)\big/J,\qquad J=\bigl(x_{gz}+x_g:\ g\in\pit_w\bigr).
\]
If $w$ is not in the image, set $R_w(M)=0$.
\end{definition}

\begin{lemma}\label{lem:Rwpoints}
The algebra homomorphisms $R_w(M)\to\C$ are exactly the characters of representations $\rho\colon\pit_w\to\SL$ with $\rho(z)=-I$. Such representations correspond, up to the action of $H^1(M;\ZZ)$ described below, to the $\PSL$-representations of $\pi_1(M)$ with obstruction class $w$.
\end{lemma}

\begin{proof}
A homomorphism $S(\pit_w)\to\C$ is a character $x_g\mapsto\tr\rho(g)$. Since $z^2=1$, $\rho(z)$ is an element of $\SL$ of order dividing $2$; its minimal polynomial divides $T^2-1$, so it is diagonalisable with eigenvalues $\pm1$ of product $1$, i.e.\ $\rho(z)=\pm I$. The relation $x_{gz}=-x_g$ with $g=1$ gives $\tr\rho(z)=-2$, so $\rho(z)=-I$; conversely if $\rho(z)=-I$ the relation holds. A representation with $\rho(z)=-I$ descends to $\bar\rho\colon\pi_1M\to\PSL$, and $\pit_w$ is then identified with the pulled-back extension, so $w(\bar\rho)=w$. Conversely a $\bar\rho$ with obstruction class $w$ lifts to $\pit_w$ with $z\mapsto -I$, and two lifts differ by a sign character $\pi_1M\to\{\pm1\}$.
\end{proof}

\begin{remark}
If $w$ is not in the image of $H^2(\pi_1M;\ZZ)$, no $\PSL$-representation has obstruction class $w$, consistent with $R_w(M)=0$.
\end{remark}

\subsection{Grading and sign action}

The group $H^1(M;\ZZ)=\Hom(\pi_1M,\ZZ)$ acts on $\pit_w$ by the automorphisms $g\mapsto g\,z^{s(\bar g)}$, where $\bar g$ is the image of $g$ in $\pi_1M$. These automorphisms preserve $J$, so they induce algebra automorphisms of $R_w(M)$, given by $x_g\mapsto(-1)^{s(\bar g)}x_g$ (using $x_{gz}=-x_g$). Grading $x_g$ by the image of $\bar g$ in $H_1(M;\ZZ)$ (note $z\mapsto0$) makes all relations homogeneous, and as in Remark~\ref{rem:SGgrading}:

\begin{lemma}\label{lem:isotypic}
$R_w(M)=\bigoplus_{h\in H_1(M;\ZZ)}R_w(M)_h$, and $R_w(M)_h$ is the subspace on which $s\in H^1(M;\ZZ)$ acts by $(-1)^{\langle s,h\rangle}$. In particular $R_w(M)_0=R_w(M)^{H^1(M;\ZZ)}$, whose points are the $\PSL$-characters of $\pi_1M$ with obstruction class $w$.
\end{lemma}

We call $R_w(M)_0$ the \emph{unreduced coordinate ring of the component} $X^w_{\PSL}(M)$. For $w=0$ we have $\pit_0=\pi_1M\times\{1,z\}$, hence $R_0(M)\cong S(\pi_1M)$ via $x_{(g,1)}\mapsto x_g$, and $R_0(M)_0=S(\pi_1M)^{H^1(M;\ZZ)}$ is the ring of~\cite{FKL23}.

\section{Topological input}\label{sec:topology}

\subsection{Even surgery presentations}

Every closed oriented $3$-manifold is obtained by integral surgery on a framed link in $S^3$ (Lickorish, Wallace). Kaplan~\cite{Kap79} showed that one can moreover choose all framings to be \emph{even}. We fix such a presentation once and for all.

\begin{notation}\label{not:surgery}
$L=L_1\cup\dots\cup L_n\subset S^3$ is a link with even framings $f_k$, and $A=(A_{kl})$ its linking matrix: $A_{kk}=f_k$ and $A_{kl}=\lk(L_k,L_l)$ for $k\neq l$. We write
\begin{itemize}
\item $N=S^3\setminus\nu(L)$ for the link exterior. The manifold $M$ is obtained by gluing solid tori $V_1,\dots,V_n$ to $N$ along the boundary tori $\partial\nu(L_k)$:
\[
M=N\cup V_1\cup\dots\cup V_n ;
\]
we call $V_k$ the $k$-th \emph{filling solid torus};
\item $\mu_k\subset\partial\nu(L_k)$ for the meridian of $L_k$;
\item $m_k\subset\partial\nu(L_k)$ for the $f_k$-framed longitude of $L_k$. The gluing is chosen so that $m_k$ bounds a meridian disc of $V_k$; in particular $m_k$ is null-homotopic in $M$. Since $\mu_k$ meets $m_k$ once on $\partial V_k$, the curve $\mu_k$ is isotopic in $V_k$ to the core of $V_k$;
\item $\Abar$ for $A$ reduced mod $2$; it is a symmetric matrix over $\ZZ$ with zero diagonal.
\end{itemize}
\end{notation}

\begin{remark}[Curves versus group elements]\label{rem:abuse}
Fix a base point in $N$ and, for each $k$, a path from it to $\partial\nu(L_k)$. This turns the curves $\mu_k$ and $m_k$ into elements of $\pi_1N$, which we denote by the same letters. Different choices of paths change these elements by conjugation. All statements below involving $m_k\in\pi_1N$ (normal closures, the ideal $I_e$ of Section~\ref{sec:proof}, trace functions) are invariant under conjugation, so this abuse of notation is harmless. By van Kampen, $\pi_1M=\pi_1N/\langle\!\langle m_1,\dots,m_n\rangle\!\rangle$.
\end{remark}

\subsection{Mod-$2$ cohomology: Bocksteins, $\mathrm{Sq}^1$ and the Wu formula}\label{subsec:Sq}

We recall the facts used below; see Hatcher~\cite[\S3.E, \S4.L]{Hat02} and Milnor--Stasheff~\cite[\S8, \S11]{MS74}. Here $X$ is a CW complex and $M$ a closed manifold.

\begin{enumerate}[label=\textbf{(F\arabic*)},ref=(F\arabic*),leftmargin=*]
\item\label{F:dual} \emph{Cup product and intersection.} Every $a\in H^1(M;\ZZ)$ is Poincaré dual to a closed embedded hypersurface $F_a$ (possibly non-orientable), and $\langle a,x\rangle$ counts intersections of a loop representing $x$ with $F_a$ mod $2$. Cup products correspond to transverse intersections: $a\cup b$ is dual to $F_a\cap F_b$, and for $\dim M=3$, $\langle abc,[M]\rangle=\#(F_a\cap F_b\cap F_c)\bmod 2$.

\item\label{F:Bockstein} \emph{Bocksteins and $\mathrm{Sq}^1$.} The sequence $0\to\Z\xrightarrow{2}\Z\to\ZZ\to0$ gives an exact sequence $H^k(X;\Z)\xrightarrow{\rho_2}H^k(X;\ZZ)\xrightarrow{\beta}H^{k+1}(X;\Z)\xrightarrow{2}H^{k+1}(X;\Z)$, where $\beta$ is the \emph{integral Bockstein}. So $\beta(a)=0$ if and only if $a$ lifts to an integral class, and $\beta=0$ on $H^k(X;\ZZ)$ if $H^{k+1}(X;\Z)$ has no $2$-torsion. The operation $\mathrm{Sq}^1=\rho_2\circ\beta$ satisfies (a) $\mathrm{Sq}^1a=a\cup a$ for $a$ of degree $1$, and (b) the Cartan formula $\mathrm{Sq}^1(x\cup y)=\mathrm{Sq}^1x\cup y+x\cup\mathrm{Sq}^1y$.

\item\label{F:Wu} \emph{The Wu formula.} By Poincaré duality, $y\mapsto\langle\mathrm{Sq}^1y,[M]\rangle$ on $H^{n-1}(M;\ZZ)$ equals $y\mapsto\langle v_1\cup y,[M]\rangle$ for a unique $v_1$, the first \emph{Wu class}. Wu's theorem $w(M)=\mathrm{Sq}(v)$~\cite[Theorem~11.14]{MS74} gives: (a) $v_1=w_1(M)$, so if $M$ is orientable then $\langle\mathrm{Sq}^1y,[M]\rangle=0$ for all $y$; (b) for a closed surface $F$, $\langle w_1(F)^2,[F]\rangle=\langle w_2(F),[F]\rangle\equiv\chi(F)\pmod 2$, using~\cite[Corollary~11.12]{MS74} for the last step.

\item\label{F:linking} \emph{The linking form.} Let $M$ be a closed oriented $3$-manifold. For $y,y'\in\operatorname{Tors}H_1(M;\Z)$, choose $m\geq1$ and a $2$-chain $S$ with $\partial S=m\,y$; then $\lambda(y,y')=\frac1m\,(S\cdot y')\in\Q/\Z$. It is symmetric and non-degenerate. If $a\in H^1(M;\ZZ)$ and $b=\PD^{-1}(\beta a)$, then $\lambda(b,y)=\frac12\langle a,y\rangle$ for every torsion $y$: lifting $F_a$ to an integral chain $\widetilde F$ by orienting it locally gives $\partial\widetilde F=2b$, so $\lambda(b,y)=\frac12(\widetilde F\cdot y)$.
\end{enumerate}

\subsection{Homology of surgered manifolds}

By Alexander duality $H_1(N;\Z)$ is free on $\mu_1,\dots,\mu_n$, and a curve $\gamma\subset N$ has class $\sum_k\lk(L_k,\gamma)\,\mu_k$. In particular $[m_k]=\sum_l A_{lk}\mu_l$. Filling kills the $m_k$, so
\[
H_1(M;\ZZ)=\coker\bigl(\Abar\colon(\ZZ)^n\to(\ZZ)^n\bigr),\qquad H^1(M;\ZZ)=\Hom(H_1(M;\ZZ),\ZZ)=\ker\Abar,
\]
where $v\in\ker\Abar$ corresponds to the class $a$ with $\langle a,\mu_k\rangle=v_k$, and the evaluation pairing is $\langle v,[y]\rangle=v^{T}y$. The map $H_1(N;\ZZ)\to H_1(M;\ZZ)$ is the quotient map, and its kernel is spanned by the classes $a_k:=\Abar e_k=[m_k]$. Integrally, $H_1(M;\Z)=\coker A$.

\subsection{Skein modules of surgered manifolds}

\begin{lemma}\label{lem:slides}
The inclusion $N\subset M$ induces a surjection $\Sk_\zeta(N)\to\Sk_\zeta(M)$ whose kernel is spanned by the differences $L'-L''$, where $L''$ is obtained from a framed link $L'\subset N$ by a \emph{handle slide}: one component $K_j$ of $L'$ is replaced by the band sum $K_j\#_b L_k^{f}$ of $K_j$ with an $f_k$-framed parallel copy of some $L_k$, along a band $b\subset N$.
\end{lemma}

\begin{proof}
Every link in $M$ can be isotoped off the cores of the filling solid tori $V_k$ and hence into $N$, which gives surjectivity. A generic isotopy in $M$ between links in $N$ crosses the cores of the $V_k$ transversally finitely many times. Pushing a strand across the core of $V_k$ is the same, up to isotopy in $N$, as band-summing it with the boundary of a meridian disc of $V_k$, i.e.\ with a parallel copy of $m_k$, which is an $f_k$-framed parallel copy of $L_k$. Skein relations are local and can be performed in $N$. See also~\cite{HP93,Prz99}.
\end{proof}

We also need the effect of a slide on framings and linking numbers. Orient the components; the following formulas are standard in Kirby calculus (see e.g.~\cite[Section~5.1]{GS99}).

\begin{lemma}\label{lem:slideframing}
With notation as in Lemma~\ref{lem:slides}, let $K_j'=K_j\#_bL_k^{f}$. Then, with signs depending on orientations,
\[
\operatorname{fr}(K_j')=\operatorname{fr}(K_j)+f_k\pm2\lk(K_j,L_k),\qquad \lk(K_j',K_l)=\lk(K_j,K_l)\pm\lk(L_k,K_l)\quad(l\neq j).
\]
\end{lemma}

\subsection{The cube class}

\begin{lemma}\label{lem:cubelinear}
Let $M$ be a closed oriented $3$-manifold. The map $q_M\colon H^1(M;\ZZ)\to\ZZ$, $a\mapsto\langle a^3,[M]\rangle$, is linear.
\end{lemma}

\begin{proof}
Since degree-one classes commute mod $2$, $(a+b)^3=a^3+b^3+a^2b+ab^2$. By~\ref{F:Bockstein}(a),(b), $a^2b+ab^2=\mathrm{Sq}^1(a)\,b+a\,\mathrm{Sq}^1(b)=\mathrm{Sq}^1(ab)$. By~\ref{F:Wu}(a), $\langle\mathrm{Sq}^1(ab),[M]\rangle=0$ because $M$ is orientable.
\end{proof}

\begin{definition}
The \emph{cube class} $x_0=x_0(M)\in H_1(M;\ZZ)$ is the unique class with $\langle a,x_0\rangle=\langle a^3,[M]\rangle$ for all $a\in H^1(M;\ZZ)$.
\end{definition}

\begin{lemma}\label{lem:cubechi}
Let $F\subset M$ be a closed embedded surface (possibly non-orientable) and let $a\in H^1(M;\ZZ)$ be Poincaré dual to $[F]$. Then $\langle a^3,[M]\rangle\equiv\chi(F)\pmod2$. Consequently $x_0\cdot F\equiv\chi(F)$ for every closed embedded surface. If $H_1(M;\Z)$ has no $2$-torsion then $x_0=0$.
\end{lemma}

\begin{proof}
By~\ref{F:dual}, $\langle a^3,[M]\rangle=\langle (a|_F)^2,[F]\rangle$, and $a|_F$ is the first Stiefel--Whitney class of the normal line bundle $\nu_F$ (it detects which loops in $F$ reverse the side of $F$). Since $M$ is orientable, $w_1(\nu_F)=w_1(F)$. By~\ref{F:Wu}(b), $\langle w_1(F)^2,[F]\rangle\equiv\chi(F)$. Every class in $H_2(M;\ZZ)$ is represented by an embedded surface, which gives the second statement. If $H_1(M;\Z)\cong H^2(M;\Z)$ has no $2$-torsion, then $\beta=0$ by~\ref{F:Bockstein}, so $a^2=\mathrm{Sq}^1a=\rho_2\beta a=0$ for all $a$, and $x_0=0$.
\end{proof}

The next lemma computes $x_0$ from an even surgery presentation.

\begin{lemma}\label{lem:Qcube}
In Notation~\ref{not:surgery}, let $a\in H^1(M;\ZZ)$ correspond to $v\in\ker\Abar$, and lift $v$ to a $0/1$ vector in $\Z^n$. Then
\[
\langle a^3,[M]\rangle\equiv Q(v):=\tfrac12\,v^TAv\pmod 2 .
\]
\end{lemma}

\begin{proof}
Since $A$ has even diagonal, $v^TAv$ is even. Write $Av=2u$ with $u\in\Z^n$; this is possible because $\Abar v=0$. Recall $H_1(M;\Z)=\coker A$ in the meridian basis, and let $\lambda$ be the linking form~\ref{F:linking}.

\emph{(i) Surgery formula for $\lambda$} (Seifert; see e.g.~\cite[Section~5.3]{GS99}). If $y,y'\in\operatorname{Tors}H_1(M;\Z)$ and $my=[A\xi]$ for some $\xi\in\Z^n$ and $m\geq1$, then $\lambda(y,y')=\pm\tfrac1m\,\xi^Ty'\in\Q/\Z$, where $y'$ is represented by a vector in $\Z^n$.

The class $[u]$ is torsion, since $2[u]=[Av]=0$, and by (i) with $m=2$, $\xi=v$ we get $\lambda([u],y)=\tfrac12v^Ty=\tfrac12\langle a,y\rangle$ for all torsion $y$. Let $b=\PD^{-1}(\beta a)$. By~\ref{F:linking} and non-degeneracy of $\lambda$, $b=[u]$.

By~\ref{F:Bockstein}, $a^2=\mathrm{Sq}^1a=\rho_2(\beta a)$, so
\[
\langle a^3,[M]\rangle=\langle a\cup\rho_2(\beta a),[M]\rangle=\langle a,b\rangle\bmod 2 .
\]
By~\ref{F:linking}, $\tfrac12\langle a,b\rangle\equiv\lambda(b,b)\pmod 1$, so $\langle a^3,[M]\rangle\equiv 2\lambda(b,b)\pmod 2$, where $\lambda(b,b)\in\{0,\tfrac12\}$ is lifted to $\{0,\tfrac12\}\subset\Q$. Finally, by (i), $\lambda(b,b)=\lambda([u],[u])=\tfrac12v^Tu=\tfrac14v^TAv\pmod 1$, hence $\langle a^3,[M]\rangle\equiv\tfrac12v^TAv\pmod 2$.
\end{proof}

\begin{remark}
One can check directly that $Q$ is linear on $\ker\Abar$ and does not depend on the integral lift of $v$: $Q(v+v')-Q(v)-Q(v')=v^TAv'\equiv0$ and $Q(v+2y)\equiv Q(v)$. Lemma~\ref{lem:Qcube} shows moreover that $Q$ does not depend on the surgery presentation.
\end{remark}

\section{Proof of Theorem A}\label{sec:proof}

\subsection{Strategy}\label{subsec:strategy}

The link exterior $N$ is a submanifold of $S^3$, where linking numbers and writhes are honest integers. We use them to renormalise every link in $N$ by a fourth root of unity, so that the skein relations at $A=i$ become the skein relations at $A=-1$ (Step~1). By Bullock--Przytycki--Sikora this identifies $\Sk_i(N)$ with $S(\pi_1N)$. Filling the solid tori back in adds the handle-slide relations, which in the renormalised picture read
\[
x_{g m_k}=\pm x_g,
\]
where the sign depends not only on $k$ but on the whole slid link (Step~2), so these relations do not form an ideal. In Step~3 we rescale every element of $S(\pi_1N)$ of homology class $x\in H_1(N;\ZZ)$ by a sign $(-1)^{q(x)}$. After this rescaling, the sign in the relation for a slide over $L_k$ depends only on $k$: it is a fixed sign $(-1)^{e_k}$, the same for all links. Such a function $q$ exists exactly when the vector $e=(e_1,\dots,e_n)$ has class $h+x_0$ in $H_1(M;\ZZ)$; this is where even framings and the cube class enter. The resulting quotient of $S(\pi_1N)$ is the twisted character ring $R_w(M)$ (Steps~4--6).

Throughout, $\zeta=i$; the case $\zeta=-i$ is obtained by complex conjugation of all normalisations (Remark~\ref{rem:minusi}).

\subsection{Step 1: renormalisation in the link exterior}

Let $L'\subset N\subset S^3$ be a framed link. Choose a diagram of $L'$ in $S^3$ whose blackboard framing is the given framing, and an orientation of each component. Let $c(L')$ be the number of components and
\[
w(L')=\sum_j\operatorname{fr}(K_j)+2\sum_{j<l}\lk(K_j,K_l)\ \in\Z,
\]
which equals the writhe of the diagram. Define
\[
\eps(L')=(-1)^{c(L')}\,i^{-w(L')}.
\]

\begin{lemma}\label{lem:epswelldefined}
$\eps(L')$ depends only on the isotopy class of $L'$ in $N$ (not on orientations or diagrams).
\end{lemma}

\begin{proof}
Framings and linking numbers are isotopy invariants in $S^3$, and an isotopy in $N$ is an isotopy in $S^3$. Reversing the orientation of $K_j$ changes $w$ by $-4\sum_{l\neq j}\lk(K_j,K_l)\equiv0\pmod4$.
\end{proof}

\begin{proposition}\label{prop:renormalisation}
The linear map $T\colon\Sk_{-1}(N)\to\Sk_i(N)$, $L'\mapsto\eps(L')L'$, is a well-defined isomorphism.
\end{proposition}

\begin{proof}
We must show that $T$ maps the relations at $A=-1$ into the relations at $A=i$; the inverse $L'\mapsto\eps(L')^{-1}L'$ is treated identically. At $A=-1$ the relations are $L_X+L_0+L_\infty$ and $L'\sqcup U+2L'$; at $A=i$ they are $L_X-iL_0+iL_\infty$ and $L'\sqcup U-2L'$.

For the second relation, $\eps(L'\sqcup U)=-\eps(L')$, so $T(L'\sqcup U+2L')=-\eps(L')(L'\sqcup U-2L')$.

For the first relation, it suffices to show
\begin{equation}\label{eq:ratios}
\frac{\eps(L_0)}{\eps(L_X)}=-i,\qquad \frac{\eps(L_\infty)}{\eps(L_X)}=i,
\end{equation}
because then $T(L_X+L_0+L_\infty)=\eps(L_X)(L_X-iL_0+iL_\infty)$. Orient $L_X$ and let $s=\pm1$ be the sign of the crossing. Recall that the $A$-smoothing of a positive crossing is the oriented (Seifert) smoothing, and the $A$-smoothing of a negative crossing is the other one. Denote by $L_{\mathrm{or}}$ and $L_{\mathrm{no}}$ the oriented and non-oriented smoothings. We compute $c$ and $w\bmod 4$ for them.

All three diagrams $L_X$, $L_{\mathrm{or}}$, $L_{\mathrm{no}}$ agree outside a small disc $D$ around the crossing, and their crossings other than the one in $D$ are in natural bijection. In $L_{\mathrm{or}}$ every strand keeps the orientation it had in $L_X$, so these crossings keep their signs. In $L_{\mathrm{no}}$ one has to reverse the orientation of some of the arcs of $L_X\setminus D$ to obtain a consistent orientation, and a crossing changes sign exactly when one of its two strands lies on a reversed arc and the other does not. We use repeatedly that two closed curves in general position in the plane meet in an even number of points.

\emph{Case 1: the two strands at the crossing belong to the same component $K$ of $L_X$.} Removing $D$ cuts $K$ into two arcs, $\alpha$ and $\beta$; each of them starts and ends on $\partial D$. Closing them up inside $D$ as in the oriented smoothing gives two closed curves $\hat\alpha,\hat\beta$, which are the two components of $L_{\mathrm{or}}$ coming from $K$. Hence $c(L_{\mathrm{or}})=c+1$ and $w(L_{\mathrm{or}})=w-s$. In $L_{\mathrm{no}}$ the arcs $\alpha$ and $\beta$ are joined into a single component, and to orient it consistently one must reverse $\alpha$. So the crossings that change sign are those between $\alpha$ and $\beta$, and those between $\alpha$ and the other components of $L_X$. Since $\hat\alpha$ and $\hat\beta$ are disjoint inside $D$, the number of crossings between $\alpha$ and $\beta$ equals the number of intersection points of the closed curves $\hat\alpha,\hat\beta$, which is even. Likewise $\hat\alpha$ crosses each other component an even number of times. A sum of an even number of terms $\pm1$ is even, so reversing these signs changes $w$ by a multiple of $4$: $c(L_{\mathrm{no}})=c$ and $w(L_{\mathrm{no}})\equiv w-s\pmod4$.

\emph{Case 2: the strands belong to different components $K_1,K_2$ of $L_X$.} Both smoothings merge $K_1\setminus D$ and $K_2\setminus D$ into one component, so $c(L_{\mathrm{or}})=c(L_{\mathrm{no}})=c-1$, and $w(L_{\mathrm{or}})=w-s$. In $L_{\mathrm{no}}$ one must reverse the arc $K_2\setminus D$. The crossings that change sign are those between $K_2\setminus D$ and $K_1\setminus D$, and those between $K_2\setminus D$ and the other components. The closed curves $K_1$ and $K_2$ meet an even number of times in the plane; one of these intersections is the smoothed crossing, so there is an odd number of crossings between $K_1\setminus D$ and $K_2\setminus D$, and their signs sum to an odd number. The crossings of $K_2$ with each other component are even in number. Hence $w(L_{\mathrm{no}})\equiv w-s+2\pmod4$.

Now~\eqref{eq:ratios} is a direct check from $\eps=(-1)^ci^{-w}$:

\begin{center}
\begin{tabular}{lcc}
 & $\eps(L_0)/\eps(L_X)$ & $\eps(L_\infty)/\eps(L_X)$\\\hline
Case 1, $s=+1$ ($L_0=L_{\mathrm{or}}$) & $(-1)\cdot i^{1}=-i$ & $i^{1}=i$\\
Case 1, $s=-1$ ($L_0=L_{\mathrm{no}}$) & $i^{-1}=-i$ & $(-1)\cdot i^{-1}=i$\\
Case 2, $s=+1$ ($L_0=L_{\mathrm{or}}$) & $(-1)\cdot i^{1}=-i$ & $(-1)\cdot i^{-1}=i$\\
Case 2, $s=-1$ ($L_0=L_{\mathrm{no}}$) & $(-1)\cdot i^{-3}=-i$ & $(-1)\cdot i^{-1}=i$
\end{tabular}
\end{center}
This proves the proposition.
\end{proof}

\begin{example}
For the $0$-framed Hopf link $H$ one has $H=4$ in $\Sk_{-1}(S^3)$ and $H=-4$ in $\Sk_i(S^3)$, consistent with $\eps(H)=(-1)^2i^{-2}=-1$.
\end{example}

Combining with Theorem~\ref{thm:PS}, we get an isomorphism
\begin{equation}\label{eq:PsiN}
\Psi_N\colon\Sk_i(N)\xrightarrow{\ \cong\ }S(\pi_1N),\qquad L'\mapsto\eps(L')^{-1}P_{L'}.
\end{equation}
It respects the $H_1(N;\ZZ)$-gradings of both sides.

\subsection{Step 2: the slide relations}

\begin{lemma}\label{lem:sliderelation}
Let $L''$ be obtained from $L'$ by sliding a component over $L_k$ (Lemma~\ref{lem:slides}). Then
\[
\Psi_N(L'-L'')\;\in\;\C^\times\cdot\Bigl(P_{L''}-c\,P_{L'}\Bigr),\qquad c=(-1)^{f_k/2+x'_k},
\]
where $x'_k=\lk(L_k,L')\bmod 2$ is the $k$-th coordinate of $[L']\in H_1(N;\ZZ)$.
\end{lemma}

\begin{proof}
Slides do not change the number of components. By Lemma~\ref{lem:slideframing},
\[
w(L'')-w(L')\equiv f_k+2\lk(K_j,L_k)+2\sum_{l\neq j}\lk(L_k,K_l)= f_k+2\lk(L_k,L')\pmod 4,
\]
since $2x\equiv-2x\pmod 4$. Hence $\eps(L'')/\eps(L')=i^{-f_k}(-1)^{\lk(L_k,L')}=(-1)^{f_k/2+x'_k}$, using that $f_k$ is even. Now $\Psi_N(L'-L'')=\eps(L')^{-1}P_{L'}-\eps(L'')^{-1}P_{L''}=-\eps(L'')^{-1}\bigl(P_{L''}-c\,P_{L'}\bigr)$.
\end{proof}

In $P_{L''}$ the factor $-x_{g_j}$ of the slid component is replaced by $-x_{g_jm'}$, where $m'=\gamma m_k^{\pm1}\gamma^{-1}$ for a path $\gamma$ determined by the band. By choosing the band, $g_j$ and $\gamma$ can be arbitrary.

\begin{remark}\label{rem:notideal}
The sign $c$ depends on the slid link $L'$, not only on the component being slid. So the span of the elements $P_{L''}-cP_{L'}$ is not an ideal of $S(\pi_1N)$. Step~3 repairs this.
\end{remark}

\subsection{Step 3: untwisting the signs}

Fix $h\in H_1(M;\ZZ)$ and let $C_h\subset H_1(N;\ZZ)$ be its preimage. It is a coset of the subgroup spanned by $a_k=\Abar e_k=[m_k]$, and slides move links within $C_h$, from $x$ to $x+a_k$.

\begin{lemma}\label{lem:untwist}
Let $e\in(\ZZ)^n$. There is a function $q\colon C_h\to\ZZ$ with
\begin{equation}\label{eq:qincrement}
q(x+a_k)-q(x)=e_k+\tfrac{f_k}{2}+x_k\qquad(x\in C_h,\ 1\le k\le n)
\end{equation}
if and only if the class of $e$ in $\coker\Abar=H_1(M;\ZZ)$ equals $h+x_0$. In that case $q$ is unique up to an additive constant.
\end{lemma}

\begin{proof}
Consider the graph with vertex set $C_h$ and an edge from $x$ to $x+a_k$ labelled by the increment~\eqref{eq:qincrement}. The coset $C_h$ is a torsor for the group $\im\Abar$, which is generated by $a_1,\dots,a_n$; a presentation of $\im\Abar\cong(\ZZ)^n/\ker\Abar$ is given by the relations $a_k+a_k=0$, $a_k+a_l=a_l+a_k$ and $\sum_kv_ka_k=0$ for $v\in\ker\Abar$. A function $q$ with prescribed increments exists if and only if the increments sum to zero around each of these relation loops, starting from every vertex $x$. We check the three kinds.
\begin{itemize}
\item \emph{Twice $a_k$:} the sum is $(e_k+\frac{f_k}{2}+x_k)+(e_k+\frac{f_k}{2}+x_k+A_{kk})\equiv f_k\equiv0$. Here we use that the framings are even.
\item \emph{$a_k$ then $a_l$ versus $a_l$ then $a_k$:} the difference of the two sums is $A_{lk}-A_{kl}=0$, since $A$ is symmetric.
\item \emph{$v\in\ker\Abar$:} apply the slides $k\in\operatorname{supp}v$ in increasing order. The sum is
\[
\sum_kv_ke_k+\sum_kv_k\tfrac{f_k}{2}+\sum_kv_kx_k+\sum_{l<k}v_lv_kA_{lk}
= v^Te+v^Tx+Q(v),
\]
since $\frac12v^TAv=\sum_kv_k\frac{f_k}2+\sum_{l<k}v_lv_kA_{lk}$. Here $v^Tx=\langle a,h\rangle$, $v^Te=\langle a,[e]\rangle$, and $Q(v)=\langle a,x_0\rangle$ by Lemma~\ref{lem:Qcube}, where $a$ is the class corresponding to $v$.
\end{itemize}
So $q$ exists if and only if $\langle a,[e]+h+x_0\rangle=0$ for all $a\in H^1(M;\ZZ)$, i.e.\ $[e]=h+x_0$. Uniqueness up to a constant holds because the graph is connected.
\end{proof}

From now on fix $e$ with $[e]=h+x_0$ and $q$ as in the lemma.

\subsection{Step 4: the relations form an ideal}

Let $V_h=\bigoplus_{x\in C_h}S(\pi_1N)_x$ and define a linear automorphism $\Theta$ of $V_h$ by $\Theta=(-1)^{q(x)}$ on $S(\pi_1N)_x$. Let $I_e\subset S(\pi_1N)$ be the ideal generated by
\[
x_{gm'}-(-1)^{e_k}x_g\qquad (g\in\pi_1N,\ m'\text{ a conjugate of }m_k^{\pm1},\ 1\le k\le n).
\]
It is homogeneous for the $H_1(M;\ZZ)$-grading, because $gm'$ and $g$ have the same image in $H_1(M;\ZZ)$.

\begin{proposition}\label{prop:ideal}
$\Sk^h_i(M)\cong V_h/\Psi_N(\mathcal R_h)\cong \bigl(S(\pi_1N)/I_e\bigr)_h$, where $\mathcal R_h$ is the span of the slide relations $L'-L''$ with $[L']\in C_h$.
\end{proposition}

\begin{proof}
By Lemma~\ref{lem:slides} and the grading, $\Sk^h_i(M)=\bigl(\bigoplus_{x\in C_h}\Sk^x_i(N)\bigr)/\mathcal R_h$, and $\Psi_N$ identifies this with $V_h/\Psi_N(\mathcal R_h)$. By Lemma~\ref{lem:sliderelation}, $\Psi_N(\mathcal R_h)$ is spanned by the elements $P_{L''}-cP_{L'}$. Writing $x'=[L']$ and $x''=x'+a_k=[L'']$,
\[
\Theta\bigl(P_{L''}-cP_{L'}\bigr)=(-1)^{q(x'')}\Bigl(P_{L''}-c\,(-1)^{q(x'')-q(x')}P_{L'}\Bigr)=(-1)^{q(x'')}\Bigl(P_{L''}-(-1)^{e_k}P_{L'}\Bigr),
\]
because $c\,(-1)^{q(x'')-q(x')}=(-1)^{f_k/2+x'_k}(-1)^{e_k+f_k/2+x'_k}=(-1)^{e_k}$ by~\eqref{eq:qincrement}. Hence $\Theta\Psi_N(\mathcal R_h)$ is the span of the elements
\[
P_{L''}-(-1)^{e_k}P_{L'}=\pm\,x_{g_1}\cdots x_{g_{r-1}}\bigl(x_{gm'}-(-1)^{e_k}x_g\bigr)
\]
with total degree in $C_h$. Products of generators $x_g$ span $S(\pi_1N)$, every homotopy class is represented by a knot, and every conjugate of $m_k^{\pm1}$ is realised by a suitable band. So this span is exactly $(I_e)_h$, and $\Theta$ induces $V_h/\Psi_N(\mathcal R_h)\cong V_h/(I_e)_h=(S(\pi_1N)/I_e)_h$.
\end{proof}

\subsection{Step 5: from the link exterior to the central extension}

Let $y_e=\sum_ke_k[\mu_k]\in H_1(M;\ZZ)$ be the class of $e$. Recall from Notation~\ref{not:surgery} that $V_k$ is the $k$-th filling solid torus, that $m_k$ bounds its meridian disc, and that $\mu_k$ is isotopic in $M$ to the core $\Lambda_k$ of $V_k$; so $y_e$ is also the class of $\sum_ke_k\Lambda_k$. As in Remark~\ref{rem:abuse}, we regard $m_k$ as an element of $\pi_1N$, well defined up to conjugation. Define
\[
H_e=\bigl(\pi_1N\times\{1,z\}\bigr)\big/\langle\!\langle\,m_kz^{e_k}\ (1\le k\le n)\,\rangle\!\rangle,
\]
where $z$ is central of order $2$.

\begin{proposition}\label{prop:He}
\begin{enumerate}[label=(\alph*)]
\item $H_e/\langle z\rangle\cong\pi_1M$.
\item If $z\neq1$ in $H_e$, then $H_e$ is a central extension of $\pi_1M$ whose class $c\in H^2(\pi_1M;\ZZ)$ maps to $\PD(y_e)\in H^2(M;\ZZ)$.
\item If $\PD(y_e)$ is the image of some $c\in H^2(\pi_1M;\ZZ)$, then $z\neq 1$ and $H_e\cong\pit_c$ as extensions.
\item $S(\pi_1N)/I_e\cong S(H_e)/(x_{gz}+x_g)$. In particular, $S(\pi_1N)/I_e\cong R_{\PD(y_e)}(M)$, and this ring is $0$ if $\PD(y_e)$ is not in the image of $H^2(\pi_1M;\ZZ)$.
\end{enumerate}
\end{proposition}

\begin{proof}
(a) Killing $z$ leaves $\pi_1N/\langle\!\langle m_k\rangle\!\rangle=\pi_1M$ by van Kampen.

(b) By (a), $\langle z\rangle\cong\ZZ$ is the kernel of $H_e\to\pi_1M$ and is central. To identify the class, by Lemma~\ref{lem:H2injective} it suffices to evaluate on closed surfaces $F\subset M$, which represent all of $H_2(M;\ZZ)$. Make $F$ transverse to the cores $\Lambda_k$ of the filling solid tori $V_k$, so that $F\cap V_k$ is a union of meridian discs and $F^\circ=F\cap N$ has boundary circles parallel to the curves $m_k$. In the free group $\pi_1F^\circ$, the product of commutators $\prod[a_i,b_i]$ (or $\prod c_i^2$) equals a product of conjugates of the boundary loops. Each boundary loop maps to a conjugate of $m_{k}^{\pm1}$ in $\pi_1N$, hence to $z^{e_k}$ in $H_e$. By Lemma~\ref{lem:surfaceeval} the extension class evaluates on $[F]$ to $\sum e_{k}$ over the intersection points of $F$ with the cores, i.e.\ to $\langle\PD(y_e),[F]\rangle$.

(c) We first show that $c$ pulls back to $0$ in $H^2(\pi_1N;\ZZ)$. By Lemma~\ref{lem:H2injective} it is enough to show that $\PD(y_e)$ restricts to $0$ in $H^2(N;\ZZ)$. Since $H_1(N;\Z)$ is free, $H^2(N;\ZZ)=\Hom(H_2(N;\ZZ),\ZZ)$, and $H_2(N;\ZZ)$ is spanned by the boundary tori $\partial\nu(L_k)$, which bound the solid tori $V_k$ in $M$. So the restriction vanishes, and the map $\pi_1N\to\pi_1M$ lifts to $\phi\colon\pi_1N\to\pit_c$. Then $\phi(m_k)=z^{e'_k}$ for some $e'\in(\ZZ)^n$. The computation in (b), applied to $\pit_c$ and $\phi$, shows $\PD(y_{e'})=\PD(y_e)$, so $e'-e=\Abar s$ for some $s\in(\ZZ)^n=\Hom(\pi_1N,\ZZ)$ (with $s(\mu_l)=s_l$). Replacing $\phi$ by $g\mapsto\phi(g)z^{s(g)}$ changes $\phi(m_k)$ by $z^{s(m_k)}=z^{(\Abar s)_k}$, so we may assume $e'=e$. Then $\phi$ induces $H_e\to\pit_c$, $z\mapsto z$, which commutes with the projections to $\pi_1M$ and is onto on the central subgroups. Hence it is an isomorphism and $z\ne1$ in $H_e$.

(d) The quotient map $\pi_1N\to H_e$ induces $S(\pi_1N)\to S(H_e)/(x_{gz}+x_g)$, which kills $I_e$ because $x_{gm'}=x_{gz^{\pm e_k}}=(-1)^{e_k}x_g$ there. It is surjective since $H_e$ is generated by the image of $\pi_1N$ and $z$, and $x_{gz}=-x_g$. For the inverse, send $x_{\bar gz^\delta}\mapsto(-1)^\delta x_{g}$ for $g\in\pi_1N$. This is well defined: if $\bar g z^{\delta}=\bar g'z^{\delta'}$ in $H_e$, then $g'$ is obtained from $g$ by multiplying with conjugates of $m_k^{\pm1}$, and $\delta'-\delta$ is the corresponding sum of the $e_k$; the generators of $I_e$ give $x_{g'}=(-1)^{\delta-\delta'}x_g$ modulo $I_e$. It respects the relations of $S(H_e)$, because $x_{ab}+x_{ab^{-1}}$ with $a=\bar gz^\delta$, $b=\bar hz^{\delta'}$ maps to $(-1)^{\delta+\delta'}(x_{gh}+x_{gh^{-1}})=(-1)^{\delta+\delta'}x_gx_h$. It kills $x_{gz}+x_g$. The two maps are mutually inverse. Finally, if $z=1$ in $H_e$ then $x_g=x_{gz}=-x_g$ forces $2=x_1=0$, so the ring is $0$; by (b)--(c) this happens exactly when $\PD(y_e)$ is not in the image of $H^2(\pi_1M;\ZZ)$.
\end{proof}

\subsection{Step 6: conclusion}

\begin{proof}[Proof of Theorem A]
Let $h\in H_1(M;\ZZ)$ and choose $e$ with $[e]=y_e=h+x_0$ (Lemma~\ref{lem:untwist}). By Propositions~\ref{prop:ideal} and~\ref{prop:He}(d),
\[
\Sk^h_i(M)\cong\bigl(S(\pi_1N)/I_e\bigr)_h\cong R_w(M)_h,\qquad w=\PD(h+x_0).
\]
The gradings match because the isomorphism of Proposition~\ref{prop:He}(d) is compatible with the maps to $H_1(M;\ZZ)$. The explicit form of the isomorphism follows by composing $\Psi_N$, $\Theta$ and Proposition~\ref{prop:He}(d): a link $L'\subset N$ with $[L']=x\in C_h$ goes to $(-1)^{q(x)}\eps(L')^{-1}\prod_j(-x_{\tilde g_j})$.
\end{proof}

\begin{remark}[Independence of choices]
The left-hand side $\Sk^h_i(M)$ and the right-hand side $R_w(M)_h$ are intrinsic: $x_0$ is intrinsic by Lemma~\ref{lem:Qcube}, and $\pit_w$ is determined by $w$. The isomorphism itself depends on the surgery presentation only up to the choice of $q$ (an overall sign) and the automorphisms $g\mapsto gz^{s(\bar g)}$ of $\pit_w$, which act on $R_w(M)_h$ by the scalar $(-1)^{\langle s,h\rangle}$. So the isomorphism is canonical up to an overall sign on each graded piece.
\end{remark}

\begin{remark}[The case $\zeta=-i$]\label{rem:minusi}
Replace $\eps$ by its complex conjugate $\bar\eps=(-1)^ci^{w}$. Since the relations at $A=-i$ are the complex conjugates of those at $A=i$, Proposition~\ref{prop:renormalisation} holds verbatim, and Lemma~\ref{lem:sliderelation} gives the same sign $c=i^{f_k}(-1)^{x'_k}=(-1)^{f_k/2+x'_k}$. The rest of the proof is unchanged. (Alternatively, use Barrett's isomorphism $\Sk_\zeta(M)\cong\Sk_{-\zeta}(M)$~\cite{Bar99}.)
\end{remark}

\begin{remark}[Comparison with~\cite{FKL23}]\label{rem:FKL}
For $h=0$ and $H_1(M;\Z)$ without $2$-torsion, $x_0=0$ and Theorem~A gives $\Sk^0_{\pm i}(M)\cong R_0(M)_0=S(\pi_1M)^{H^1(M;\ZZ)}$, which is Corollary~A$'$. Frohman, Kania-Bartoszynska and L\^e prove this using generalised Heegaard splittings; the absence of $2$-torsion enters their argument through a writhe computation, and they give an example showing that their map does not descend when $H_1$ has $2$-torsion. Theorem~A explains this: in the presence of $2$-torsion the even part generally lives on the component $w=\PD(x_0)$, which may be a component of non-liftable characters.
\end{remark}

\subsection{Consequence: every graded piece has full support}\label{subsec:support}

Theorem~A identifies $\Sk^h_{\pm i}(M)$ with the $\chi_h$-isotypic part of $R_w(M)$, where $\chi_h(s)=(-1)^{\langle s,h\rangle}$ and $w=\PD(h+x_0)$. In general an isotypic part of a ring with a finite group action can vanish at points whose stabiliser acts by a non-trivial character. The cube class is exactly what prevents this.

\begin{lemma}\label{lem:stabharmless}
Let $w=\PD(h+x_0)$ and let $y$ be a $\C$-point of $\Spec R_w(M)$. Then $\chi_h$ is trivial on the stabiliser of $y$ in $\Gamma=H^1(M;\ZZ)$.
\end{lemma}

\begin{proof}
Let $\rho\colon\pit_w\to\SL$ be a semisimple representation with character $y$ and $\rho(z)=-I$, and let $s\neq0$ fix $y$. The representation $s\cdot\rho\colon g\mapsto(-1)^{s(\bar g)}\rho(g)$ is semisimple with the same character, hence conjugate to $\rho$: there is $D\in\SL$ with
\begin{equation}\label{eq:Dtwist}
D\rho(g)D^{-1}=(-1)^{s(\bar g)}\rho(g)\qquad(g\in\pit_w).
\end{equation}
\emph{Claim: if $s(\bar g)=1$ then $\tr\rho(g)=0$ and $\rho(g)^2=-I$; and the elements $\rho(g)$ with $s(\bar g)=0$ pairwise commute.} Taking traces in~\eqref{eq:Dtwist} gives $\tr\rho(g)=0$ when $s(\bar g)=1$, and a trace-zero element of $\SL$ squares to $-I$ by Cayley--Hamilton. For the second part, $D\neq\pm I$ since $s\neq0$ and $\rho(g)$ is invertible. If $\rho$ is irreducible, $D^2$ commutes with the image of $\rho$, so $D^2=\pm I$, hence $D^2=-I$; the elements with $s(\bar g)=0$ commute with $D$, so they lie in the centraliser of $D$, a maximal torus, which is abelian. If $\rho$ is reducible, it is diagonal (being semisimple), so its image is abelian.

Now let $F\subset M$ be a closed embedded surface Poincaré dual to $s$; if $F$ is disconnected, apply the following to each component and add. For a loop $\gamma$ in $F$, $s(\gamma)$ is the intersection number of a push-off of $\gamma$ with $F$, which is $1$ exactly when $\gamma$ reverses the normal direction of $F$; since $M$ is orientable this means $s|_{\pi_1F}=w_1(F)$. We compute $\langle w,[F]\rangle$ with Lemma~\ref{lem:surfaceeval}, using lifts in $\pit_w$ of generators of $\pi_1F$.
\begin{itemize}
\item If $F$ is orientable of genus $g$, all its loops have $s=0$, so the images under $\rho$ of the lifts $\tilde a_i,\tilde b_i$ commute by the claim, and $\rho\bigl(\prod[\tilde a_i,\tilde b_i]\bigr)=I$. Since $\rho(z)=-I$, Lemma~\ref{lem:surfaceeval} gives $\langle w,[F]\rangle=0\equiv\chi(F)$.
\item If $F$ is non-orientable with standard one-sided generators $c_1,\dots,c_k$, then $s(c_i)=w_1(F)(c_i)=1$, so $\rho(\tilde c_i)^2=-I$ by the claim, and $\rho\bigl(\prod\tilde c_i^{\,2}\bigr)=(-I)^k$. So $\langle w,[F]\rangle\equiv k\equiv\chi(F)\pmod2$.
\end{itemize}
In both cases $\langle s\cup w,[M]\rangle=\langle w,[F]\rangle\equiv\chi(F)\equiv\langle s^3,[M]\rangle=\langle s,x_0\rangle$ by Lemma~\ref{lem:cubechi}. Therefore
\[
\langle s,h\rangle=\langle s\cup\PD(h),[M]\rangle=\langle s\cup w,[M]\rangle+\langle s,x_0\rangle=0 .\qedhere
\]
\end{proof}

\begin{lemma}\label{lem:semiinvariant}
Let a finite abelian group $\Gamma$ act on a finitely generated commutative $\C$-algebra $R$, let $\chi\colon\Gamma\to\{\pm1\}$ be a character, and let $y$ be a $\C$-point of $\Spec R$ with $\chi|_{\Stab(y)}=1$. Then there is $F\in R^\chi=\{f:\ s\cdot f=\chi(s)f\}$ with $F(y)\neq0$.
\end{lemma}

\begin{proof}
The orbit $\Gamma y$ is a finite set of maximal ideals, so by the Chinese remainder theorem there is $f\in R$ with $f(y)=1$ and $f(y')=0$ for $y'\in\Gamma y\setminus\{y\}$. Put $F=\sum_{s\in\Gamma}\chi(s)\,s\cdot f$. Then $F\in R^\chi$ and $F(y)=\sum_{s\in\Stab(y)}\chi(s)=|\Stab(y)|\neq0$.
\end{proof}

\begin{corollary}\label{cor:support}
For every $h\in H_1(M;\ZZ)$, with $w=\PD(h+x_0)$,
\[
\dim_\C\Sk^h_{\pm i}(M)\ \geq\ \bigl|X^w_{\PSL}(M)\bigr| ,
\]
the number of $\PSL$-characters of $\pi_1M$ with obstruction class $w$ (possibly infinite). Consequently $\dim_\C\Sk_{\pm i}(M)\geq|X_{\PSL}(M)|$.
\end{corollary}

\begin{proof}
Recall that $\Gamma=H^1(M;\ZZ)$ acts on $R=R_w(M)$ by the sign twists $x_g\mapsto(-1)^{s(\bar g)}x_g$, and that $\chi_h(s)=(-1)^{\langle s,h\rangle}$. Let $R_0=R^\Gamma$ and $R_h=R^{\chi_h}$, so that $\Sk^h_{\pm i}(M)\cong R_h$ by Theorem~A, and $R_h$ is an $R_0$-module. The points of $X^w_{\PSL}(M)$ are the $\Gamma$-orbits in $\Spec R$, i.e.\ the maximal ideals $\mathfrak m$ of $R_0$ (Lemma~\ref{lem:isotypic}). Fix such an orbit and a point $y$ in it. By Lemmas~\ref{lem:stabharmless} and~\ref{lem:semiinvariant} there is $F\in R_h$ with $F(y)\neq0$. Then the localisation $(R_h)_{\mathfrak m}$ is non-zero: otherwise $rF=0$ for some $r\in R_0\setminus\mathfrak m$, and evaluating at $y$ gives $r(y)F(y)=0$ with both factors non-zero.

Suppose $\dim_\C R_h=d<\infty$. Then $R_0$ acts on $R_h$ through the finite-dimensional algebra $R_0/\operatorname{Ann}(R_h)$, which has at most $d$ maximal ideals. Every maximal ideal $\mathfrak m$ with $(R_h)_{\mathfrak m}\neq0$ contains $\operatorname{Ann}(R_h)$, so there are at most $d$ of them. Hence $|X^w_{\PSL}(M)|\le d$. Summing over $h$, and using that $h\mapsto\PD(h+x_0)$ is a bijection onto $H^2(M;\ZZ)$, gives the last statement.
\end{proof}

\begin{remark}
Lemma~\ref{lem:stabharmless} is the conceptual reason for the shift by $x_0$: with any other pairing between graded pieces and components, some isotypic parts would vanish at points with non-trivial stabilisers. For lens spaces this is visible in Example~\ref{ex:lens}: the characters with $\lambda=\pm i$ have non-trivial stabiliser, and they always land in the even part.
\end{remark}

\section{Examples}\label{sec:examples}

\begin{example}[$S^3$ and $\Z/2$-homology spheres]
If $H_1(M;\ZZ)=0$ there is a single graded piece, $x_0=0$, $w=0$, and Theorem~A gives $\Sk_{\pm i}(M)\cong S(\pi_1M)$, the same answer as at $A=-1$. This recovers part of Sikora's results~\cite{Sik01}.
\end{example}

\begin{example}[Lens spaces]\label{ex:lens}
Let $M=L(p,q)$. If $p$ is odd, $H_1(M;\ZZ)=0$ and $\Sk_{\pm i}(M)\cong S(\Z/p)$, of dimension $\frac{p+1}{2}$ (characters $\lambda+\lambda^{-1}$ with $\lambda^p=1$). Let $p=2m$ be even. Then $H^1(M;\ZZ)=\ZZ$ is generated by $a$, and $a^2=\mathrm{Sq}^1a$ vanishes if and only if $a$ lifts to $\Z/4$-coefficients (as $\mathrm{Sq}^1$ is the Bockstein of $\ZZ\to\Z/4\to\ZZ$), i.e.\ if and only if $4\mid p$. By Poincaré duality $a^3\neq0$ if and only if $a^2\neq0$. So
\[
x_0\neq0\iff p\equiv 2\pmod 4 .
\]
Let $t$ be a generator of $\pi_1M=\Z/p$. Points of $R_w$ are $\lambda\in\C^*$ modulo $\lambda\sim\lambda^{-1}$, with $\lambda^{p}=1$ for $w=0$ and $\lambda^p=-1$ for $w\neq0$ (where $\lambda$ is an eigenvalue of the image of a lift of $t$). The sign action is $\lambda\mapsto-\lambda$; it has a fixed point only at $\lambda=\pm i$, which lies on the component with $\lambda^p=(-1)^m$. Counting $H^1$-orbits whose stabiliser acts trivially on the relevant character:
\begin{center}
\begin{tabular}{lccc}
 & $x_0$ & $\dim\Sk^0_{\pm i}$ & $\dim\Sk^1_{\pm i}$\\\hline
$m$ even & $0$ & $\frac{m}{2}+1$ (on $w=0$) & $\frac m2$ (on $w\neq0$)\\
$m$ odd & $\neq0$ & $\frac{m+1}{2}$ (on $w\neq0$) & $\frac{m+1}{2}$ (on $w=0$)
\end{tabular}
\end{center}
In both cases the total is $m+1=\lfloor p/2\rfloor+1$, which agrees with the theorem of Hoste--Przytycki that $\Sk(L(p,q))$ is free of rank $\lfloor p/2\rfloor+1$~\cite{HP93}. (For $m$ odd the even and odd parts have the same dimension, so the dimension count alone does not detect the shift by $x_0$; the next example does.)
\end{example}

\begin{example}[$\mathbb{RP}^3$]\label{ex:RP3}
Here $p=2$, $m=1$, $x_0\neq0$. Theorem~A says that the even part $\Sk^0_{\pm i}(\mathbb{RP}^3)\cong\C$ is evaluation at the non-liftable $\PSL$-character (the generator maps to an element of order $2$ in $\PSL$, whose lifts have trace $0$), and the odd part is evaluation at the trivial character. This can be checked by hand. Present $\mathbb{RP}^3$ as $2$-surgery on the unknot, so that $N$ is a solid torus and $\Sk(N)=\Z[A^{\pm1}][z]$, with $z$ the core. Sliding a trivial knot over the surgery curve produces the $(2,1)$-cable of the core with framing $2$, and expanding its single crossing gives
\[
z^2=(1+A^{-2})(1+A^{-4})\cdot\varnothing\quad\text{in }\Sk(\mathbb{RP}^3).
\]
This equals $4$ at $A=-1$, matching $\tr(\pm I)^2=4$, but $0$ at $A=\pm i$. The even element $z^2$ therefore cannot be detected by any liftable character; it vanishes exactly as $\tr(\tilde\rho(t))^2$ vanishes at the non-liftable character.
\end{example}

\begin{example}[$S^1\times S^2$]\label{ex:S1S2}
$H_1=\Z$ is torsion-free, so $x_0=0$. For $h=1$, $w=\PD(1)$ evaluates non-trivially on the sphere $\{pt\}\times S^2$, while $H^2(\pi_1;\ZZ)=H^2(\Z;\ZZ)=0$. So $w$ is not in the image and $\Sk^1_{\pm i}(S^1\times S^2)=0$. For $h=0$, $\Sk^0_{\pm i}\cong S(\Z)^{\ZZ}=\C[x_t^2]$, which is infinite-dimensional. This is consistent with Hoste--Przytycki's computation $\Sk(S^1\times S^2)\cong\Z[A^{\pm1}]\oplus\bigoplus_{j\geq1}\Z[A^{\pm1}]/(1-A^{2j+4})$~\cite{HP95}. At $A=\pm i$ we have $1-A^{2j+4}=1-(-1)^j$, so the summands with $j$ even survive and those with $j$ odd vanish; in particular $\Sk_{\pm i}(S^1\times S^2)$ is infinite-dimensional, as predicted. (The generator of the $j$-th summand is a polynomial of degree $j$ in the core, not simply $j$ parallel copies of it, so matching individual summands with graded pieces requires more care; we do not need this.)
\end{example}

\begin{example}[$T^3$]\label{ex:T3}
Since $H_1(T^3;\Z)$ is torsion-free, $x_0=0$. The even part is $\Sk^0_{\pm i}(T^3)\cong S(\Z^3)^{(\ZZ)^3}$, which is infinite-dimensional. Let $\gamma_1,\gamma_2,\gamma_3$ be the coordinate circles, and $h=[\gamma_1]$. Writing $T_{kl}$ for the coordinate torus spanned by $\gamma_k,\gamma_l$, the class $w=\PD(h)$ satisfies $\langle w,[T_{23}]\rangle=1$ and $\langle w,[T_{12}]\rangle=\langle w,[T_{13}]\rangle=0$. By Lemma~\ref{lem:surfaceeval}, in $\pit_w$ the lifts $\tilde\gamma_2,\tilde\gamma_3$ satisfy $\tilde\gamma_2\tilde\gamma_3=z\,\tilde\gamma_3\tilde\gamma_2$, while $\tilde\gamma_1$ commutes with both. Let $\rho\colon\pit_w\to\SL$ with $\rho(z)=-I$. Then $P=\rho(\tilde\gamma_2)$ and $Q=\rho(\tilde\gamma_3)$ anticommute: $PQ=-QP$. Taking traces of $P=-QPQ^{-1}$ gives $\tr P=0$, and similarly $\tr Q=0$, so $P^2=Q^2=-I$. Up to conjugation one may then take
\[
P=\mathbf i:=\begin{pmatrix} i&0\\0&-i\end{pmatrix},\qquad Q=\mathbf j:=\begin{pmatrix}0&1\\-1&0\end{pmatrix},
\]
the matrices in $\mathrm{SU}(2)$ representing the quaternions $\mathbf i,\mathbf j$ (they satisfy $\mathbf i\mathbf j=-\mathbf j\mathbf i$). Since $\rho(\tilde\gamma_1)$ commutes with $\mathbf i$ and $\mathbf j$, it is $\pm I$. So the characters with $\rho(z)=-I$ form two points, exchanged by the sign action of $s$ with $s(\gamma_1)=1$; this is a single orbit, whose stabiliser $\{s:s(\gamma_1)=0\}$ acts trivially on the character $s\mapsto(-1)^{\langle s,h\rangle}$. Hence the reduced scheme underlying $R_w(T^3)_h$ is a single point, and in particular $\Sk^{h}_{\pm i}(T^3)\neq0$. The same holds for each of the seven non-zero classes $h$. Note that the odd parts are supported on non-liftable characters, even though $H_1(T^3;\Z)$ is torsion-free.
\end{example}

\section{Torsion: proof of Corollary B}\label{sec:torsion}

\subsection{Three ingredients}

\begin{proposition}[Belletti--Detcherry~\cite{BD24}]\label{prop:BD}
Let $M$ be a closed oriented $3$-manifold. If $\dim_\C\Sk_{i}(M)=\infty$, then $\Sk(M)$ has $(A^2+1)$-torsion.
\end{proposition}

This is a consequence of~\cite[Theorem~2.1]{BD24} and its proof. The idea: by the finiteness theorem of Gunningham--Jordan--Safronov~\cite{GJS23}, $\dim_{\Q(A)}\Sk(M;\Q(A))<\infty$, and Belletti--Detcherry show that if $\dim_\C\Sk_\zeta(M)$ exceeds this generic dimension then $\Sk(M)$ has torsion supported at $\zeta$. Over $\Z[A^{\pm1}]$ the corresponding prime is the minimal polynomial $A^2+1$ of $\zeta=i$.

\begin{proposition}\label{prop:Zentner}
Every closed oriented $3$-manifold $M\neq S^3$ admits a representation $\bar\rho\colon\pi_1M\to\PSL$ with non-trivial (equivalently, non-central) image.
\end{proposition}

\begin{proof}
If $H_1(M;\Z)\neq0$ there is a surjection $\pi_1M\to\Z$ or $\pi_1M\to\Z/p$ for a prime $p$, and $\PSL$ contains elements of infinite order and of every finite order. If $H_1(M;\Z)=0$ then $M$ is an integral homology sphere different from $S^3$, and Zentner's theorem~\cite{Zen18} gives an irreducible representation $\pi_1M\to\SL$; its image in $\PSL$ is non-trivial.
\end{proof}

\begin{lemma}\label{lem:tracevaries}
Let $A,B\in\SL$ be non-central. Then $C\mapsto\tr(ACBC^{-1})$ is a non-constant regular function on $\SL$.
\end{lemma}

\begin{proof}
Up to conjugation, $A=\operatorname{diag}(a,a^{-1})$ with $a\neq\pm1$, or $A=\pm\begin{psmallmatrix}1&1\\0&1\end{psmallmatrix}$. Write $X=CBC^{-1}=(x_{kl})$. In the first case $\tr(AX)=(a-a^{-1})x_{11}+a^{-1}\tr B$; in the second $\tr(AX)=\pm(\tr B+x_{21})$. Since $B$ is not scalar, it is conjugate to the companion matrix $\begin{psmallmatrix}0&-1\\1&t\end{psmallmatrix}$, $t=\tr B$, and conjugating that by $\begin{psmallmatrix}1&u\\0&1\end{psmallmatrix}$ gives $(1,1)$-entry $u$; by a lower triangular unipotent one varies $x_{21}$ similarly. So both $x_{11}$ and $x_{21}$ are non-constant on the conjugacy class of $B$.
\end{proof}

\subsection{Positive-dimensional components for connected sums}

Let $M$ be closed and not irreducible. By the Kneser--Milnor prime decomposition, either $M\cong S^1\times S^2$, or $M=M_1\#M_2$ with $M_1,M_2\neq S^3$. Suppose we are in the second case and write $G_j=\pi_1M_j$, so $\pi_1M=G_1*G_2$, and
\[
H^2(M;\ZZ)=H^2(M_1;\ZZ)\oplus H^2(M_2;\ZZ).
\]

\begin{proposition}\label{prop:posdim}
Let $M=M_1\#M_2$ with $M_1,M_2\neq S^3$. Then some component $X^w_{\PSL}(M)$ of the $\PSL$-character variety of $M$ is positive-dimensional; in particular it has infinitely many points.
\end{proposition}

\begin{proof}
Choose non-trivial representations $\bar\rho_j\colon G_j\to\PSL$ (Proposition~\ref{prop:Zentner}), with obstruction classes $w_j$, and put $w=w_1+w_2$. For $C\in\SL$ consider the \emph{twisted} representation
\[
\bar\rho_C=\bar\rho_1*\bigl(C\bar\rho_2C^{-1}\bigr)\colon G_1*G_2\to\PSL .
\]
Its obstruction class is $w$ for every $C$: restricted to each free factor it is $w_j$, and conjugation does not change obstruction classes. The group $\pit_w$ is the amalgamated product $\pit_{w_1}*_{\langle z\rangle}\pit_{w_2}$ of central extensions of $G_1$ and $G_2$. Choosing lifts $\tilde\rho_j\colon\pit_{w_j}\to\SL$ with $z\mapsto-I$, we get representations $\tilde\rho_C=\tilde\rho_1*C\tilde\rho_2C^{-1}$ of $\pit_w$ with $z\mapsto-I$, i.e.\ points $y_C$ of $\Spec R_w(M)$.

Pick $\gamma\in G_1$, $\beta\in G_2$ with $\bar\rho_1(\gamma)\neq1\neq\bar\rho_2(\beta)$, and lifts $\tilde\gamma,\tilde\beta\in\pit_w$. Then $\tilde\rho_1(\tilde\gamma)$ and $\tilde\rho_2(\tilde\beta)$ are non-central, and by Lemma~\ref{lem:tracevaries} the function
\[
C\mapsto x_{\tilde\gamma\tilde\beta}(y_C)=\tr\bigl(\tilde\rho_1(\tilde\gamma)\,C\tilde\rho_2(\tilde\beta)C^{-1}\bigr)
\]
is a non-constant regular function on the irreducible variety $\SL$, so it takes infinitely many values. Hence the family $C\mapsto y_C$ meets infinitely many points of $\Spec R_w(M)$, and since the closure of its image is irreducible, it lies in a positive-dimensional component. The quotient map $\Spec R_w(M)\to X^w_{\PSL}(M)$ by the finite group $H^1(M;\ZZ)$ is finite-to-one, so $X^w_{\PSL}(M)$ is positive-dimensional as well.
\end{proof}

\subsection{Proof of Corollary B}

\begin{proof}[Proof of Corollary B]
If $M\cong S^1\times S^2$, then $\Sk_{\pm i}(M)$ is infinite-dimensional by Example~\ref{ex:S1S2}. Otherwise $M=M_1\#M_2$ with $M_j\neq S^3$. By Proposition~\ref{prop:posdim} some $X^w_{\PSL}(M)$ is infinite, and by Corollary~\ref{cor:support} the graded piece $\Sk^h_{\pm i}(M)$ with $h=\PD^{-1}(w)+x_0$ is infinite-dimensional. In both cases Proposition~\ref{prop:BD} gives $(A^2+1)$-torsion in $\Sk(M)$.
\end{proof}

\begin{remark}
For $M=\mathbb{RP}^3\#\mathbb{RP}^3$ the only non-trivial choice is $\bar\rho_j$ of order $2$, with $w_j=s_j^2$ where $s_j$ generates $H^1(\mathbb{RP}^3;\ZZ)$. Then $w=s_1^2+s_2^2=\PD(x_0)$, so $h=0$ and the infinite family of skeins lives in the even part. Here every point of the family has the non-trivial stabiliser $s_1+s_2$, so the cube class is genuinely needed in Lemma~\ref{lem:stabharmless}.

This is compatible with Mroczkowski's computation of $\Sk(\mathbb{RP}^3\#\mathbb{RP}^3)$~\cite{Mro11}. He presents the module as $\Z[A^{\pm1}]\oplus\Z[A^{\pm1}]\oplus\Z[A^{\pm1}][t]/S$ (\cite[Theorem~1]{Mro11}), where odd and even powers of $t$ lie in different classes of $H_1(\mathbb{RP}^3\#\mathbb{RP}^3;\ZZ)$. In~\cite[Proposition~5]{Mro11} (numbering of the arXiv version) he exhibits, for every even $n\geq2$, a torsion element of $t$-degree $n$, hence in the even part, annihilated by $A+A^{-1}=A^{-1}(A^2+1)$; this is the $(A^2+1)$-torsion in the even part predicted above. The other torsion elements found there, of odd $t$-degree $n\equiv1\pmod 4$, are annihilated by $A^2+A^{-2}$, which does not vanish at $A=\pm i$, so they are not detected by our argument.
\end{remark}

\section{Remarks and questions}\label{sec:remarks}

\begin{enumerate}[label=(\arabic*)]
\item \emph{Non-reduced character schemes.} Theorem~A is an isomorphism with the unreduced ring $R_w(M)_h$, not with the coordinate ring of the underlying variety. This matters: $\SL$-character schemes of $3$-manifolds are in general not reduced. Kapovich and Millson~\cite{KM17} show that representation schemes of $3$-manifold groups can have essentially arbitrary singularities, and Detcherry~\cite{Det26} (completing~\cite{DKS24}) gives explicit examples among small Seifert manifolds, where the non-reducedness occurs at abelian characters. Consequently $\dim\Sk^h_{\pm i}(M)$ counts points of $X^{w}_{\PSL}(M)$ \emph{with multiplicity}, and it would be interesting to find a manifold where nilpotents of a twisted component $R_w(M)$, $w\neq0$, are visible in $\Sk_{\pm i}(M)$. In the examples of Section~\ref{sec:examples} (lens spaces, $S^1\times S^2$) the dimensions agree with the reduced count.
\item \emph{No global product.} Frohman--Kania-Bartoszynska--L\^e make $\Sk^0_{\pm i}(M)$ an algebra and the graded pieces $\Sk^h_{\pm i}(M)$ with $h$ orthogonal to $H_2(M;\ZZ)$ into modules over it; for closed $M$ the latter condition forces $h=0$. Theorem~A shows why one should not expect more: $\Sk^h_{\pm i}(M)$ lives over the component $X^{\PD(h+x_0)}_{\PSL}(M)$, while $\Sk^0_{\pm i}(M)$ lives over $X^{\PD(x_0)}_{\PSL}(M)$, and there is no natural map between functions on different components. For $T^3$ one can make this concrete using the relation of the punctured torus: the odd element $x$ is non-zero (Example~\ref{ex:T3}), and this is incompatible with any action of $\Sk^0_{\pm i}(T^3)$ on $\Sk^{[x]}_{\pm i}(T^3)$ by disjoint union up to signs.
\item \emph{Manifolds with boundary.} The proof uses closedness only through the surgery presentation and Poincaré duality. For manifolds with boundary one expects a relative version with $w\in H^2(M,\partial M;\ZZ)$; Sikora's computation for knot complements~\cite{Sik01} is the case $x_0=0$.
\item \emph{Other roots of unity.} At roots of unity $\zeta$ with $\zeta^4\neq1$ the Chebyshev--Frobenius homomorphism of Bonahon--Wong and L\^e relates $\Sk_\zeta(M)$ to $\Sk_{\pm1}(M)$ or $\Sk_{\pm i}(M)$. It would be interesting to combine Theorem~A with these maps to detect $\Phi_n(A)$-torsion for $n\equiv0\pmod 4$.
\end{enumerate}


\end{document}